\documentclass[11pt]{article}
\usepackage[letterpaper,left=1in,right=1in,top=.81in,bottom=.82in]{geometry}
\PassOptionsToPackage{hyperfootnotes=false}{hyperref}
\usepackage{amsmath,amssymb,amsthm,mathtools,booktabs,array,graphicx,hyperref,enumitem}
\usepackage{titling}

\hypersetup{hidelinks,pdfauthor={Peter Burton and Kate Juschenko},pdftitle={Nonsoficity of the dyadic de Cornulier--Thom group}}
\newtheorem{mainthm}{Theorem}

\newtheorem{theorem}{Theorem}[section]
\newtheorem{lemma}[theorem]{Lemma}

\theoremstyle{definition}
\theoremstyle{remark}\newtheorem{remark}[theorem]{Remark}
\newcommand{\Z}{\mathbb Z}\newcommand{\Q}{\mathbb Q}
\newcommand{\GL}{\mathrm{GL}}\newcommand{\SL}{\mathrm{SL}}\newcommand{\Sym}{\mathrm{Sym}}
\newcommand{\ord}{\operatorname{ord}}\newcommand{\tr}{\operatorname{tr}}

\newcommand{\id}{\mathrm{id}}\newcommand{\eps}{\varepsilon}
\setlist{topsep=3pt,itemsep=2pt,parsep=1pt}
\numberwithin{equation}{section}

\title{The dyadic de Cornulier--Thom group is hyperlinear and nonsofic}
\thanksmarkseries{arabic}
\author{Peter Burton\thanks{\url{peterburton1728@gmail.com}}\thanksgap{0.35em} and Kate Juschenko\thanks{\url{k.juschenko@austin.utexas.edu}}}
\date{\today}
\begin{document}
\maketitle
\begin{abstract}
We prove that the dyadic de Cornulier--Thom group, which is hyperlinear, is nonsofic. The same criterion gives hyperlinear nonsofic central quotients of the rational Jacobi groups in symplectic rank at least five. These results newly establish the existence of hyperlinear nonsofic groups.
\end{abstract}

\subsection*{Brief introduction}

We begin with a brief review of the state of the art on our topic prior to our contribution. Until the summer of 2026, the existence of nonsofic groups was unproved and highly sought-after. In \cite{openai}, OpenAI models constructed the first nonsofic group with heavy reliance on the work of Kun and Thom in \cite{kun,kt}. Subsequently, several examples of nonsofic and nonhyperlinear groups appeared, including \cite{alt,ersoy,ff,ktwreath,st}. This left crucially open a follow-up question which had also been central to the field: is every hyperlinear group sofic?

De Cornulier constructed a group in \cite{cornulier} which Thom showed to be hyperlinear in \cite{thom}. Several features led researchers in the area to suspect for some time that this elegant example might be nonsofic, and this article confirms this intuition. We take the liberty of referring to this group as the `dyadic de Cornulier--Thom group'. 

\section{The group and the obstruction}\label{sec:witness}

We present some basic definitions.
For a nonempty finite set $V$, write $\Sym(V)$ for its permutation group and
\[
 d_V(p,q)=\frac{|\{v\in V:p(v)\ne q(v)\}|}{|V|}
\]
for normalized Hamming distance. For a complex $d\times d$ matrix $A=\{A_{ij}\}$, let
$\tr_d(A)=d^{-1}\sum_{i=1}^d A_{ii}$ and
$\|A\|_{2,d}=\tr_d(A^*A)^{1/2}$, where $A^*$ is the conjugate transpose.
Write $I_d$ for the identity matrix and $U(d)=\{A:A^*A=AA^*=I_d\}$ for the unitary $d\times d$ matrices.
A countable group $P$ is \emph{sofic} if for every finite $F\subseteq P$ and $\varepsilon>0$ there are a nonempty finite set $V$ and a map $\sigma:P\to\Sym(V)$, with $\sigma(1)=\id_V$, such that
\[
 d_V(\sigma(g)\sigma(h),\sigma(gh))\le\varepsilon\quad(g,h\in F),\qquad
 d_V(\sigma(g),\id_V)\ge 1-\varepsilon\quad(g\in F\setminus\{1\}).
\]
It is \emph{hyperlinear} if for each such $F,\varepsilon$ there are $d\ge1$ and a map $U:P\to U(d)$, with $U(1)=I_d$, such that
\[
 \|U(g)U(h)-U(gh)\|_{2,d}\le\varepsilon\quad(g,h\in F),\qquad
 \lvert \tr_d(U(g))\rvert \le\varepsilon\quad(g\in F\setminus\{1\}).
\]
A permutation matrix has normalized trace equal to its fraction of fixed points, and the squared normalized distance between two permutation matrices is twice their Hamming distance. Hence every sofic group is hyperlinear.

\subsection*{The matrix group}
Write $R=\Z[1/2]=\{m/2^k:m\in\Z,\ k\ge0\}$. For any commutative ring $A$ with identity, let $M_d(A)$ be the ring of $d\times d$ matrices over $A$, and $\SL_d(A)$ the group of determinant-one matrices in $M_d(A)$. Following de Cornulier and Thom \cite{cornulier,thom}, define
\[
 K_0(A)=\left\{
 \begin{pmatrix}1&*&*&*\\0&B'&*&*\\0&0&B&*\\0&0&0&1\end{pmatrix}
 : B',B\in\SL_3(A)\right\}.
\]
The four consecutive blocks have sizes $1,3,3,1$, and each star denotes an arbitrary matrix over $A$ of the corresponding size. Write $E_{ij}$ for the matrix with entry $1$ at $(i,j)$ and zero elsewhere. Multiplication on either side by $z(t)=I_8+tE_{18}\in K_0(A)$ adds $t\in A$ to the $(1,8)$-entry. Thus $t\mapsto z(t)$ is an injective homomorphism from the additive group of $A$ into the center of $K_0(A)$. Our example is
\[
                     K=K_0(R)/z(\Z).
\]
Thus matrices in $K_0(R)$ represent the same element of $K$ exactly when they agree except for an integer difference in the corner. In particular $z(1/2)$ represents a nonidentity element $j$ with $j^2=1$, since $z(1/2)^2=z(1)$.
\begin{mainthm}\label{thm:main}
The dyadic de Cornulier--Thom group $K$ is nonsofic.
\end{mainthm}
Thom proved that $K$ is hyperlinear \cite[Proposition~3.3]{thom}.
\subsection*{A criterion for nonsoficity}
A unitary representation of a group $\Gamma$ on a complex Hilbert space $\mathcal H$ is a homomorphism $\pi$ into its unitary operators. Write $\mathcal H^\Gamma$ for the space of vectors fixed by every $\pi(g)$, $g\in\Gamma$. A discrete group $\Gamma$ has \emph{Kazhdan's property~\textup{(T)}} if there are a finite nonempty set $S\subset\Gamma$ and a constant $\kappa>0$ such that, in every unitary representation,
\[
 \kappa\,\operatorname{dist}(v,\mathcal H^\Gamma)
        \le \max_{s\in S}\|\pi(s)v-v\|\qquad(v\in\mathcal H).
\]
We call $(S,\kappa)$ a Kazhdan pair, and a group with property~(T) a Kazhdan group. An element $t$ \emph{normalizes} $\Gamma\le P$ if $t\Gamma t^{-1}=\Gamma$.
\begin{mainthm}\label{thm:two-normalizers}
Let $P$ be a countable group with an infinite, finitely generated subgroup $\Gamma$ having property~\textup{(T)}. Suppose that $a,b,c,j$ belong to the center of $\Gamma$, that $abc=j$, and that $j$ has order two. Suppose also that $Y,D\in P$ normalize $\Gamma$ and that
\begin{equation}\label{eq:twoactors}
 YaY^{-1}=b,\quad YbY^{-1}=c,\quad YcY^{-1}=a,\qquad
 Da^2D^{-1}=a,\quad DbD^{-1}=b .
\end{equation}
Then $P$ is nonsofic.
\end{mainthm}
The criterion is easiest to see first in a finite quotient of $P$. The images of $a,b,c$ have the same order since $Y$ cycles them. The image of $a$ is conjugate to its square, so this common order is odd. By commutativity their product, the image of $j$, also has odd order, which divides two. Thus every finite quotient trivializes $j$.

For a sofic approximation, the difficulty is that changing even two values of a permutation can change its order. Section~\ref{sec:criterion-proof} uses finite groups constructed by Kun and Thom to recover exact orders on individual components.

\subsection*{Applying Theorem~\ref{thm:two-normalizers} to $K$}
Consider the seven coordinates $(1,2,3\mid5,6,7\mid8)$ of $R^8$. On them put
\begin{equation}\label{eq:corematrix}
 \widetilde\Gamma=
 \left\{\begin{pmatrix}I_3&X&\zeta\\0&B&\xi\\0&0&1\end{pmatrix}
 : B\in\SL_3(R),\quad X\in M_3(R),\quad \xi,\zeta\in R^3\right\}.
\end{equation}
Extending these matrices by the identity on the fourth coordinate line, with zero entries between that line and the seven other coordinates, embeds $\widetilde\Gamma$ in $K_0(R)$. Let $\Gamma$ be its image in $K$. The kernel of this second map consists exactly of the integer corner translations.

In de Cornulier's construction \cite[Definition~2.4]{cornulier},
take $p=2$ and $(n_1,n_2,n_3,n_4)=(3,3,0,1)$, as \cite[Remark~2.6]{cornulier}
allows. Omitting the block of
size zero gives exactly the matrices in \eqref{eq:corematrix}. The algebraic group is
perfect with simple quotient $\mathrm{PGL}_3$ of rank two, so \cite[Lemma~2.2]{cornulier}
applies and the proof of \cite[Proposition~2.7]{cornulier} shows that
$\widetilde\Gamma$ is finitely generated and has property~(T). Both properties pass to its quotient $\Gamma$.

Identify the first $R^3$ in \eqref{eq:corematrix} with the affine functions $u+vx+wy$ in two variables, using the ordered basis $(1,x,y)$. For such a function $f$, let $n(f)$ be the matrix with corner column $\zeta=f$ and every other block equal to that of the identity, and write $[f]$ for its image in $K$. Multiplication on either side by $n(f)$ adds $f$ to the corner column of any element of $\widetilde\Gamma$. Thus $[f]$ is central in $\Gamma$, $[f][g]=[f+g]$, and $[f]=1$ precisely for integer constant functions. In particular $[x]$ has infinite order, so $\Gamma$ is infinite. Set
\[
        a=[x],\qquad b=[y],\qquad c=[1/2-x-y],\qquad j=[1/2].
\]
The relation $abc=j$ is now the identity $x+y+(1/2-x-y)=1/2$.

Let $Y$ act on these three coordinates by the linear substitution fixing $1$ and taking $(x,y)$ to $(y,1/2-x-y)$, and fix the others. Let $D$ divide the $x$-coordinate vector by two and multiply the fourth coordinate vector by two. In the ordered bases above the matrices are
\[
 Y|_{R^3}=\begin{pmatrix}1&0&1/2\\0&0&-1\\0&1&-1\end{pmatrix},
 \qquad D=\operatorname{diag}(1,1/2,1,2,1,1,1,1).
\]
Both lie in $K_0(R)$ because their diagonal blocks on coordinates $2,3,4$ and $5,6,7$ have determinant one. Each preserves the fourth coordinate line and its complementary seven-dimensional summand, and on that summand conjugation preserves the form \eqref{eq:corematrix}. Their classes in $K$, also denoted by $Y,D$, therefore normalize $\Gamma$. On central columns conjugation acts by $[f]\mapsto[Tf]$, where $T$ is the first three-dimensional block of the acting matrix. Thus $Y$ cycles $[x],[y],[1/2-x-y]$, while $D$ takes $[2x]$ to $[x]$ and fixes $[y]$. This verifies the hypotheses of Theorem~\ref{thm:two-normalizers} for $K$, proving Theorem~\ref{thm:main}.

\section{Proof of Theorem~\ref{thm:two-normalizers}}\label{sec:criterion-proof}

Suppose that $P$ is sofic. By countability we may choose maps
$\sigma_n:P\to\Sym(V_n)$ whose errors on each fixed finite set tend to zero.
Two fixed words representing the same element of $P$ then give permutations
that disagree on $o(|V_n|)$ vertices, as each multiplication in a word
adds at most its Hamming error. A word representing a nonidentity element
fixes only $o(|V_n|)$ vertices. Throughout the proof $v$ is uniform on $V_n$,
and $o(1)$ denotes a quantity tending to zero as $n\to\infty$.

\subsection*{The finite group supplied by Kun and Thom}

Fix a finite symmetric generating set $S$ for $\Gamma$. By Kun's expander
decomposition \cite[Theorem~1]{kun}, in the labeled form of
\cite[Theorem~2.5]{at}, we may change the generator
permutations on $o(|V_n|)$ vertices so that their graph splits into
components with a common expansion constant $h>0$. Thus at least $h|A|$
edges of a component leave any set $A$ occupying at most half of
it. Write $C(v)$ for the component of $v$ and $\rho(w)$ for the
permutation obtained by evaluating an $S$-word $w$ in the edited
generators. Each $\rho(w)$ preserves every component. For a fixed word
the edits change its value on only $o(|V_n|)$ vertices.

A word for a central element of $\Gamma$ almost commutes with the
generators on $V_n$. We want its restriction to a component $C$ to
represent an element of a finite group. For this purpose one uses
\emph{partial permutations} of $C$, bijections between two
subsets of $C$ \cite{at,ktwreath}.
For a partial permutation $u$, count a pair $(s,v)\in S\times C$ as an error if
\[
                         u(\rho(s)v)=\rho(s)u(v)
\]
fails or either side is undefined. The \emph{defect} $e_C(u)$ is the
number of errors divided by $|C|$. It bounds the fraction of $C$ missing
from the domain, since a missing $v$ gives an error for every $s$.
The same bound holds for the range because domain and range have the same
size. When two partial permutations agree at a vertex, both must be
defined there.

The following is the one-component case of Kun--Thom
\cite[Lemma~4.2\textup{(1)--(3)} and its scale choice]{ktwreath}, proved as in
Alekseev--Thom \cite[Proposition~3.3, Lemma~3.4, Definition~4.1, Lemma~4.2]{at}.
The earlier construction for permutations appears in \cite[Section~4]{kt}.

\begin{lemma}[Alekseev--Thom, Kun--Thom]\label{lem:kt-component}
For the expander components of the restricted sofic approximation above,
fix a constant $L\ge1$ and a sequence $\delta_n>0$ tending to zero.
After passing to a subsequence, there are numbers
$\eps_n,\eta_n\to0$ with $\delta_n/\eps_n\to0$ such that the following
hold on a family of components containing a fraction $1-o(1)$ of $V_n$.
Call a partial permutation $u$ of $C$ \emph{allowed} if $e_C(u)\le\eps_n$.
\begin{enumerate}[label=\textup{(\roman*)}]
\item \textup{Agreement.} Two allowed maps agree on at most
$\eta_n|C|$ vertices or on at least $(1-\eta_n)|C|$ vertices.
\item \textup{Repair.} Every partial permutation of defect at most
$L\eps_n$ agrees with an allowed map on at least $(1-\eta_n)|C|$ vertices.
\item \textup{The finite group.} Identify two allowed maps when they
agree on at least $4|C|/5$ vertices. Their classes form a finite group
$H_C$. To multiply two classes, compose their representatives and
take the class of an allowed map that agrees with the composition on
at least $(1-\eta_n)|C|$ vertices.
\end{enumerate}
\end{lemma}

These proofs allow any fixed repair factor $L$ and involve only $\Gamma$:
the ambient Kazhdan group of \cite[Section~4]{ktwreath} serves to match
components, done directly below. The
authors take limits along a nonprincipal ultrafilter. A subsequence on
which their error bounds tend to zero gives the lemma.

\subsection*{What happens under conjugation}

A normalizer $t$ may move one component nearly onto another. We
show that, if $tgt^{-1}=g'$ is one of our relations and $C'$ is matched
to $C$ by $t$, the element for $g$ in $H_C$ has the same order as the
element for $g'$ in $H_{C'}$.

\emph{Matching the components.}
Fix $t\in\{Y,D\}$ and put $\tau=\sigma_n(t)$. For each $s\in S$ choose
an $S$-word $w_s$ for $tst^{-1}$. The word relation gives
$\tau\rho(s)v=\rho(w_s)\tau v$ off $o(|V_n|)$ vertices. Color each $v$
by $C(\tau v)$. Since $\rho(w_s)$ preserves every component, only
$o(|V_n|)$ generator edges join different colors. In each component $C$
let $\varphi(C)$ be a most frequent color. Every other color class occupies
at most half of $C$. Summing the expansion inequality over those classes,
with each edge between colors counted at most twice, shows that $o(|V_n|)$
vertices lie outside their component's most frequent color.

Thus $C(\tau v)=\varphi(C(v))$ with probability $1-o(1)$. The same argument
for $t^{-1}$ and $\tau^{-1}$ gives a reverse choice $\psi$ with
$C(v)=\psi(C(\tau v))$ with probability $1-o(1)$. With that probability
the pair $C=C(v)$, $C'=C(\tau v)$ satisfies both $\varphi(C)=C'$ and $\psi(C')=C$.
Over all mutual pairs, both $\sum |\tau C\setminus C'|$ and
$\sum|C'\setminus\tau C|$ are $o(|V_n|)$. Discarding the pairs with
large relative errors therefore gives, uniformly on the remaining pairs,
\begin{equation}\label{eq:kt-overlap}
                         |\tau C\mathbin{\triangle}C'|=o(|C|).
\end{equation}
In particular $|C'|/|C|=1+o(1)$ on the remaining pairs, and by Markov's inequality
the discarded components contain $o(|V_n|)$ vertices on each side.

\emph{Representing the central elements.}
Fix $S$-words $w_g$ for $g\in\{a,b,c,j\}$ and put $w_{a^2}=w_aw_a$. A \emph{test}
at a vertex is one of these identities: each $\rho(w_g)$ commutes with every
$\rho(s)$ and $\rho(w_h)$; $\rho(w_a)\rho(w_b)\rho(w_c)=\rho(w_j)$; $\rho(w_j)^2$ fixes
the vertex and $\rho(w_j)$ moves it; and, for both $t$, $\tau\rho(s)=\rho(w_s)\tau$ and
$\tau\rho(w_g)=\rho(w_{g'})\tau$ for the relations $tgt^{-1}=g'$ of \eqref{eq:twoactors}.
Each test fails on $o(|V_n|)$ vertices, so by Markov's inequality with weights
$|C|/|V_n|$ there is $\delta_n\to0$ bounding, off
$o(|V_n|)$ vertices, the fraction of failures on each component and the relative overlap
errors of its pairs. Apply Lemma~\ref{lem:kt-component} with this
$\delta_n$ and $L>\sum_s|w_s|$ for both $t$. Call a component \emph{retained}
if it obeys these bounds and lies in the family of the lemma, and a matched pair
retained if both components are; by
\eqref{eq:kt-overlap} the other pairs contain $o(|V_n|)$ vertices.

On a retained $C$ each of the five $\rho(w_g)$
has defect at most $|S|\delta_n$, hence is allowed for large $n$.
Denote its class by $g_C$. Consider $j_C$ first. Since $j^2=1$,
the square of its word agrees with the identity on a fraction $1-o(1)$
of $C$. Repairing that square still gives the identity class.
The word for $j$ itself moves a fraction $1-o(1)$ of $C$, so its class
is different from the identity. Thus $j_C$ has order exactly two.
The same multiplication rule gives commuting elements $a_C,b_C,c_C$
with $a_Cb_Cc_C=j_C$. For a product of central words we use the
corresponding product of their classes, so in particular $(a^2)_C=a_C^2$.

For the passage between components we use the overlap argument of
Kun--Thom \cite[Lemma~4.3 with formula~(7), and its proof]{ktwreath} in the
following form.

\begin{lemma}[Transport on a matched pair]\label{lem:kt-transport}
Let $(C,C')$ be a retained pair for $t$. There is an injective
homomorphism $\iota_{t,C}:H_{C'}\to H_C$. If $tgt^{-1}=g'$ is one of
the prescribed relations between central words, then
$\iota_{t,C}(g'_{C'})=g_C$.
\end{lemma}

\begin{proof}
Let $\theta$ be the restriction of $\tau=\sigma_n(t)$ to the vertices
of $C$ that land in $C'$. Pull back an allowed map $u$ of $C'$ to the
partial map $\theta^{-1}u\theta$ of $C$. To estimate its defect, commute $u$
past $\rho(w_s)$, at the cost of at most $|w_s|\eps_n |C'|$ exceptions, one
generator test per letter. Replacing $\rho(w_s)\tau$ by $\tau\rho(s)$
and restricting to the overlap costs $O(\delta_n|C|)$ more. Indeed, each
omitted vertex or failed word test removes at most one starting point at
each occurrence because the maps are injective. Summing over $s$ shows
that the pullback has defect at most $L\eps_n$, since
$\delta_n=o(\eps_n)$ and $|C'|/|C|=1+o(1)$.

By Lemma~\ref{lem:kt-component}\textup{(ii)} this pullback can be repaired;
let $\iota_{t,C}([u])$ be the class of the repaired map. Restriction
to the overlap and repair change fractions of agreement by $o(1)$.
Part~\textup{(i)} therefore shows that the map on classes is well defined
and injective. Pulling back a composition agrees with composing the
pullbacks whenever the intermediate vertex stays in the overlap.
The omitted fraction and all repair errors tend to zero, so the products
represent the same class. Finally, $tgt^{-1}=g'$ says that the pullback
of the word for $g'$ agrees with the word for $g$ on almost all of $C$.
This proves the asserted identity.
\end{proof}

For $D$ the two identities from Lemma~\ref{lem:kt-transport} are
\[
       \iota_{D,C}(a_{C'})=a_C^2,\qquad \iota_{D,C}(b_{C'})=b_C.
\]
Injective homomorphisms preserve orders, so $a_{C'}$ has exactly the order of
$a_C^2$, and $b_{C'}$ that of $b_C$. For $Y$, the three orders are permuted cyclically.

\subsection*{The contradiction from element orders}

Write $k(u)$ for the exponent of $2$ in the order of an element $u$ of a
finite group. At the uniform vertex $v$, record
$(p,q,r)=(k(a_C),k(b_C),k(c_C))$ for $C=C(v)$, using $(0,0,0)$ on
unretained components. Record $(p',q',r')$ at $\sigma_n(D)v$ in the same
way. The triples have the same distribution because $\sigma_n(D)$ is a
permutation. By the two identities for $D$, with probability $1-o(1)$,
\[
                         p'=\max(p-1,0),\qquad q'=q .
\]

Put $m=\max(q,1)$. On a retained pair $p'<m$ holds exactly when $p\le m$.
Using equality in distribution gives
\[
 \Pr\{p<m\}=\Pr\{p'<\max(q',1)\}=\Pr\{p\le m\}+o(1).
\]
Subtracting gives $\Pr\{p=\max(q,1)\}=o(1)$. As $Y$ permutes
the three orders cyclically on retained pairs and
$\sigma_n(Y)v$ is uniform, $q=\max(r,1)$ and
$r=\max(p,1)$ also have probability $o(1)$.

Yet at least one of the three equalities holds on every retained component.
Indeed, the commuting elements $a_C,b_C,c_C,j_C^{-1}$ have product one, so
the order of each divides the least common multiple of the other
three orders, and the maximum of $p,q,r,1$ occurs at least twice.
If the maximum is $1$, an entry equal to $1$ equals the maximum of $1$
and its cyclic successor. If it exceeds $1$, two of $p,q,r$ attain it,
and one of these is the cyclic successor of the other. Either way
an equality holds. The three events thus cover vertices of
probability $1-o(1)$, a contradiction. This proves
Theorem~\ref{thm:two-normalizers}.\hfill$\square$

\begin{remark}[Other primes]
Our method, modified as follows, shows that for every prime $\ell$ the group $K_\ell=K_0(\Z[1/\ell])/z(\Z)$ is
hyperlinear and nonsofic. In Theorem~\ref{thm:two-normalizers}, take
$j$ of order $\ell$ and replace $Da^2D^{-1}=a$ by $Da^\ell D^{-1}=a$.
The component and transport lemmas apply to the fixed words $j^\ell$
and $a^\ell$. On each retained component $j_C^\ell=1$ and $j_C\ne1$.
Thus, with $k(u)=v_\ell(\ord(u))$, we have $k(j_C)=1$ and
\[
 k(a_C^\ell)=\max(k(a_C)-1,0).
\]
Transport by $D$ therefore gives the same update for $p$ and fixes $q$.
The comparison with $\max(q,1)$ and the cyclic permutation by $Y$
give the same contradiction, since the maximum of $p,q,r,1$ must
occur at least twice.

For $K_\ell$, take the subgroup in \eqref{eq:corematrix} over
$\Z[1/\ell]$ and its image in $K_\ell$, as in Section~\ref{sec:witness}.
This image is Kazhdan by the same proof.
Take $a=[x]$, $b=[y]$, $c=[1/\ell-x-y]$, and $j=[1/\ell]$.
Then $abc=j$, and $j$ has order $\ell$ modulo the integer constants.
In the matrices for $Y$ and $D$, replace $1/2$ by $1/\ell$ and $2$
by $\ell$. Then $Y$ cycles $a,b,c$, while $D$ takes $[\ell x]$ to $[x]$
and fixes $[y]$. This gives nonsoficity. Hyperlinearity follows from
\cite[Proposition~3.3]{thom}.
\end{remark}

\section{Central quotients of rational Jacobi groups}\label{sec:jacobi}

Theorem~\ref{thm:two-normalizers} also establishes nonsoficity of another known hyperlinear group. Let $V=\Q^{2n}$ with its standard symplectic form $\omega$. The Heisenberg
group $H(V)=V\times\Q$ has product
\[
 (v,t)(w,s)=(v+w,t+s+\tfrac12\omega(v,w)).
\]
The symplectic group $\mathrm{Sp}(V)$ acts by $g(v,t)=(gv,t)$. Write
$J_n=\mathrm{Sp}(V)\ltimes H(V)$ for the rational Jacobi group,
$z_n(t)=(0,t)$ for a central translation, and $P_n=J_n/z_n(\Z)$.
Among the characters of $J_n$ computed by Bekka and Francini
\cite[\S7.2]{bekka-francini}, the one that equals $e^{2\pi it}$ on
$z_n(t)$ and vanishes off the center has representation kernel $z_n(\Z)$, hence image $P_n$.

\begin{mainthm}\label{thm:jacobi}
For all $n\ge5$, the group $P_n$ is hyperlinear and nonsofic.
\end{mainthm}

\begin{proof}
Left translations of $H(V)$ and the action of $\mathrm{Sp}(V)$ give a
faithful action of $J_n$ by rational affine maps on $V\oplus\Q$.
Thus $J_n$ is rational linear. Its finitely generated subgroups are
residually finite by reduction modulo primes away from the denominators,
so $J_n$ is hyperlinear. Thom's central-quotient result
\cite[Remark~3.5]{thom} gives hyperlinearity of $P_n$.

For nonsoficity, let $\widetilde\Lambda\le K_0(R)$ be generated by
$\widetilde\Gamma$ and $Y,D$ of Section~\ref{sec:witness}, where
$R=\Z[1/2]$. Its image $\Lambda$ in $K$ contains $\Gamma$ and both normalizers,
so Theorem~\ref{thm:two-normalizers} applies to $\Lambda$. We embed $\Lambda$ in $P_5$.

The generators of $\widetilde\Lambda$ preserve the fourth coordinate line
and its seven-dimensional complement. Restriction to the complement is
faithful since the scalar on the omitted line is determined by the
determinant on the complement. In the order $(1\mid2,3,5,6,7\mid8)$
each restricted matrix is a product $N(u,v,s)d(M)$, where
\[
 N(u,v,s)=\begin{pmatrix}1&u^t&s\\0&I_5&v\\0&0&1\end{pmatrix},
 \qquad d(M)=\operatorname{diag}(1,M,1),
 \qquad M\in\GL_5(R).
\]
Use $V=\Q^5\oplus\Q^5$ with
$\omega((x,y),(x',y'))=y^tx'-{y'}^tx$. Define
\[
 N(u,v,s)\longmapsto \bigl((v,u),s-\tfrac12u^tv\bigr)\in H(V),
 \qquad
 d(M)\longmapsto\operatorname{diag}(M,M^{-t})\in\mathrm{Sp}(V).
\]
In a product of two $N$'s the corner is $s+s'+u^tv'$. Subtracting
$\tfrac12(u+u')^t(v+v')$ leaves the sum of the two corrected central
coordinates plus $\tfrac12(u^tv'-{u'}^tv)$, as required by the
Heisenberg product. Conjugation by $d(M)$ sends $(v,u)$ to
$(Mv,M^{-t}u)$ and preserves $u^tv$. The two maps therefore give an
injective homomorphism into $J_5$. The preimage of $z_5(\Z)$ consists
exactly of the integer corner translations $N(0,0,k)$, $k\in\Z$.
Their lifts to $\widetilde\Lambda$ are the integer corner translations in
$K_0(R)$, so the homomorphism induces $\Lambda\hookrightarrow P_5$.

For $n\ge5$, include $\Q^{10}$ as a symplectic summand of $\Q^{2n}$
and extend symplectic transformations by the identity on its complement.
This embeds $J_5$ in $J_n$ with $z_5(t)\mapsto z_n(t)$, hence embeds
$P_5$ in $P_n$. Since $\Lambda$ is nonsofic, so is $P_n$.
\end{proof}

\section{AI use declaration} \label{sec.AI}

The outputs of a preliminary machine-driven research phase are available at the links below. This phase involved a number of iterative `missions' by evolving multi-agent systems under the first author's governance, with the lead model initially assigned as GPT-6.2 Astra and subsequently as Claude Fable 5.2. These outputs formally verify the existence of hyperlinear nonsofic groups but lack the precise connection with the de Cornulier--Thom group and the authorial insight of the exposition in the current manuscript. We have not attempted to estimate the length that would be required to fully exposit the Lean proof, but see that as moot.

\begin{itemize}\raggedright
\item Expository note, Hexagon deposit hexagon:2611.01103: \url{https://hexagonmath.org/2611.01103}
\item Lean formalization, Palomar registration PALOMAR-2026-11-26-000010: \url{https://palomar-registry.org/entry.html?id=PALOMAR-2026-11-26-000010&version=1}\end{itemize}

\phantomsection

\bigskip
\noindent\begin{minipage}{\textwidth}% kept on one page
\textbf{Peter Burton:} \\
Department of Mathematics and Statistics\\
University of Wyoming, Dept.~3036, 1000 E.~University Ave., Laramie, WY 82071, USA \\
\url{peterburton1728@gmail.com}

\medskip
\textbf{Kate Juschenko:} \\
Department of Mathematics\\
The University of Texas at Austin, 2515 Speedway, Austin, TX 78712, USA \\
\url{k.juschenko@austin.utexas.edu}
\end{minipage}

\end{document}